\documentclass[11pt,reqno]{amsart}

\usepackage[margin=1in]{geometry}
\usepackage{amsmath,amssymb,amsthm}
\usepackage{booktabs}
\usepackage{enumitem}
\usepackage[hidelinks]{hyperref}
\usepackage{placeins}
\usepackage{tikz}
\usetikzlibrary{arrows.meta,positioning,shapes.misc}
\numberwithin{equation}{section}

\newtheorem{theorem}{Theorem}[section]
\newtheorem{proposition}[theorem]{Proposition}
\newtheorem{lemma}[theorem]{Lemma}
\newtheorem{corollary}[theorem]{Corollary}

\theoremstyle{remark}

\newcommand{\F}{\mathbb{F}}

\newcommand{\AGL}{\mathrm{AGL}}
\newcommand{\AGammaL}{\mathrm{A\Gamma L}}
\newcommand{\GL}{\mathrm{GL}}
\newcommand{\Aut}{\operatorname{Aut}}
\newcommand{\Gal}{\operatorname{Gal}}

\newcommand{\rk}{\operatorname{rk}}
\newcommand{\ord}{\operatorname{ord}}
\newcommand{\id}{\mathrm{id}}

\title[Chiral Polyhedra from One-Dimensional Affine Groups]{Chiral Polyhedra from Subgroups of $\AGL(1, \F_q)$}
\author[Y.F. Shen]{Yufeng Shen}
\address{Xi'an Jiaotong University, Xi'an, Shaanxi 710049, China}
\email{y.f.shen0710@gmail.com}
\date{\today}

\begin{document}

\begin{abstract}
We classify all abstract chiral polytopes whose automorphism groups are isomorphic to subgroups of the one-dimensional affine group $\AGL(1, \F_q)$ over a finite field $\F_q$, in both odd and even characteristics. Every such polytope has rank $3$, and its automorphism group is conjugate in $\AGL(1, \F_q)$ to a normal subgroup $\F_{p^{e'}} \rtimes H$ of $\AGL(1, \F_{p^{e'}})$ over a subfield $\F_{p^{e'}} \subseteq \F_q$. We give necessary and sufficient arithmetic conditions for $\F_{p^e} \rtimes H$ to act as the full automorphism group of a chiral polyhedron, settling a problem left open by Angelone and Schulte \cite{AngeloneSchulte2026} for proper subgroups of $\AGL(1, \F_q)$. We also determine when the resulting chiral polyhedra are properly self-dual, improperly self-dual, or non-self-dual, and count the isomorphism and duality classes in terms of Euler's totient function.
\end{abstract}

\maketitle

\section{Introduction}

Abstract polytopes are combinatorial structures with distinctive geometric, algebraic, or topological characteristics, that generalize traditional polyhedra, polytopes or tessellations.  An abstract polytope is called \emph{chiral} if its automorphism group has two orbits on the flags, with adjacent flags always lying in distinct orbits. Chiral polytopes have maximal rotational symmetry but admit no reflections, and therefore occur in enantiomorphic pairs. The general theory of chiral polytopes was developed by Schulte and Weiss \cite{SW1991}; see McMullen and Schulte \cite{MS2002} and Pellicer \cite{Pellicer2025} for comprehensive accounts. In rank $3$, finite chiral polytopes (or \emph{chiral polyhedra}) are maps on orientable surfaces, whereas the surfaces for regular polyhedra can be orientable or
non-orientable. Beyond the classical chiral maps on the torus classified by Coxeter \cite{CM1980}, early infinite families of higher-genus rotary maps were constructed from the one-dimensional affine groups $\AGL(1, \F_p)$ ($p$ prime) by Heffter \cite{Heffter1898} in 1898, and later extended to general finite fields $\F_q$ in the work of Biggs \cite{Biggs1971} and James and Jones \cite{JJ1985}. Algebraic and covering constructions of chiral polytopes of small rank have since been developed across several families of finite groups; see, for instance, \cite{CFH2021,Zhang2023b,Zhang2023a}.

Self-duality of chiral polytopes was investigated systematically by Hubard and Weiss \cite{HW2005}. Unlike regular self-dual polytopes, self-dual chiral polytopes divide into two classes according to the action of dualities on the two flag orbits: a chiral polytope is \emph{properly self-dual} if its self-dualities preserve each flag orbit, and \emph{improperly self-dual} if its self-dualities interchange the two orbits \cite[Lemma~3.1]{HW2005}. This distinction governs the structure of the extended group of automorphisms and dualities (including the behavior of polarities), determines whether the facets and vertex-figures of a self-dual chiral $4$-polytope are isomorphic or enantiomorphic, and is needed to classify and enumerate chiral polyhedra accurately up to isomorphism and duality. Determining which self-duality types can occur for a given family of automorphism groups is therefore a natural question alongside existence and enumeration; see, for example, \cite{CHOP2015, Cunningham2018, Pellicer2010}.

In a recent paper, Angelone and Schulte \cite{AngeloneSchulte2026} studied chiral and regular polyhedra arising from subgroups of the one-dimensional affine general linear group $\AGL(1, \F_q)$ for odd prime powers $q \neq 3$. They showed that the full group $\AGL(1, \F_q)$ ($q \ge 5$ odd) always occurs as the automorphism group of a chiral polyhedron of type $\{q - 1, q - 1\}$ when $q \equiv 1 \pmod 4$, or of types $\{(q - 1)/2, q - 1\}$ and $\{q - 1, (q - 1)/2\}$ when $q \equiv 3 \pmod 4$, and proved that subgroups of $\AGL(1, \F_q)$ ($q$ odd) cannot yield chiral polytopes of rank $4$ or higher. For proper subgroups $\Gamma \le \AGL(1, \F_q)$, however, they noted that it is harder to decide whether the resulting polyhedron is chiral or regular: in \cite[Theorem~4.4]{AngeloneSchulte2026} they gave a sufficient condition for regularity induced by involutions of $\AGammaL(1, \F_q)$, while leaving open the general criterion for chirality as well as the isomorphism problem for polyhedra sharing the same Schl\"afli type.

The aim of this paper is to give a complete treatment of chiral polytopes from subgroups of $\AGL(1, \F_q)$ for all prime powers $q = p^e$, including characteristic $2$. A simple subfield generation argument (Lemma~\ref{lem:subfield-gen}) shows that any generating pair in $\AGL(1, \F_q)$ satisfying the polyhedral relations is conjugate in $\AGL(1, \F_q)$ to a canonical pair $((1, \alpha), (0, \pm\alpha^{-1}))$, which generates the normal Frobenius subgroup $\F_p[\alpha] \rtimes \langle \alpha, -1 \rangle$ (for $p$ odd) or $\F_2[\alpha] \rtimes \langle \alpha \rangle$ (for $p = 2$) over the subfield $\F_p[\alpha] \subseteq \F_q$. In particular, this determines the exact translation subgroup of $\Gamma$ in \cite[Theorem~4.1]{AngeloneSchulte2026} and reduces the problem for arbitrary subgroups of $\AGL(1, \F_q)$ to normal subgroups $G = \F_{p^e} \rtimes H$ of $\AGL(1, \F_{p^e})$ whose complement $H$ generates $\F_{p^e}$ over $\F_p$. For all such groups $G$, we show in Lemma~\ref{lem:aut-agammal} that $\Aut(G) \cong \AGammaL(1, \F_{p^e})$.

From this description of $\Aut(G)$ we obtain clean arithmetic answers to existence, self-duality, and enumeration in both characteristics. When $p$ is odd and $|H| = 2k \ge 4$ divides $p^e - 1$, Theorem~\ref{thm:odd-exist} shows that $G = \F_{p^e} \rtimes C_{2k}$ is the automorphism group of a chiral polyhedron if and only if $\F_p[H] = \F_{p^e}$, that is, $p$ has multiplicative order $e$ modulo $2k$, and $-1 \notin \langle p \rangle \pmod{2k}$. Otherwise, when $-1 \in \langle p \rangle \pmod{2k}$, the polyhedron is regular. As a consequence, we see in Section~\ref{sec4:odd} that the regularity condition of \cite[Theorem~4.4]{AngeloneSchulte2026} is not necessary whenever $4 \mid l$ in $q = p^l$: for instance, in $\AGL(1, \F_{p^4})$ every element of order $p + 1$ produces a regular polyhedron whose reflection symmetry comes from the Frobenius involution of $\F_{p^2}$ and does not extend to an involution of $\AGammaL(1, \F_{p^4})$. In Theorem~\ref{thm:odd-duality} we determine the self-duality type and exact enumeration for $G = \F_{p^e} \rtimes C_{2k}$. When $e = 1$, proper self-duality never occurs and improper self-duality occurs only for $k = 2$; when $e \ge 2$, however, all three behaviors occur, governed by whether $k + 1$ or $k - 1$ lies in $\langle p \rangle \pmod{2k}$ for even $k$. 

In characteristic $2$, where every non-identity translation is an involution and $H \cong C_d$ has odd order $d \mid (2^e - 1)$, Theorem~\ref{thm:even} shows that $G = \F_{2^e} \rtimes C_d$ is the automorphism group of a chiral polyhedron if and only if $2$ has multiplicative order $e$ modulo $d$ and $-1 \notin \langle 2 \rangle \pmod d$. Every resulting polyhedron has type $\{d, d\}$ and is properly self-dual, with $\varphi(d)/(2e)$ isomorphism classes. Note that taking $d = 2^e - 1$ ($e \ge 3$) recovers the classical properly self-dual family of type $\{2^e - 1, 2^e - 1\}$ over $\F_{2^e}$; see, for instance \cite{Biggs1971, DW1980, HW2005, JJ1985}. By Schur's lemma \cite{Lang1993}, any finite primitive affine group $V \rtimes H \le \AGL(d, \F_p)$ with abelian point stabilizer $H$ embeds in $\AGL(1, \F_{p^d})$ as $\F_{p^d} \rtimes H$, so our results also classify all chiral polytopes with such automorphism groups; see Corollary~\ref{cor:all-subgroups}.

The remainder of the paper is organized as follows. In Section~\ref{sec2:chiralpoly} we review basic facts on chiral polyhedra and record their group-theoretic criteria for isomorphism and self-duality. Section~\ref{sec3:subgroups} establishes the rank restriction, the subfield generation lemma, and the isomorphism $\Aut(G) \cong \AGammaL(1, \F_q)$. Sections~\ref{sec4:odd} and~\ref{seec5:two} prove the main theorems in odd and even characteristics and illustrate them with explicit examples and tables for small prime powers.

\section{Chiral Polyhedra and Duality}\label{sec2:chiralpoly}

We briefly recall the basic notions of abstract polytopes from \cite[Chapter~2]{MS2002} and \cite{SW1991}. An \emph{abstract $n$-polytope} $\mathcal{P}$ (or polytope of \emph{rank} $n$) is a partially ordered set with a strictly monotone rank function having range $\{-1, 0, \dots, n\}$. Elements of rank $j$ are called \emph{$j$-faces}, and $\mathcal{P}$ has a unique least face $F_{-1}$ of rank $-1$ and a unique greatest face $F_n$ of rank $n$. Faces of ranks $0$, $1$, and $n - 1$ are \emph{vertices}, \emph{edges}, and \emph{facets}, respectively; when $n = 3$, $\mathcal{P}$ is called a \emph{polyhedron} and its $2$-faces are simply called \emph{faces}.

\begin{figure}[htbp]
\centering
\begin{tikzpicture}[
  scale=0.80,
  transform shape,
  >=Stealth,
  posetnode/.style={
    rounded rectangle,
    draw=black!85,
    fill=white,
    line width=0.7pt,
    minimum width=0.82cm,
    minimum height=0.56cm,
    inner sep=2pt,
    font=\normalsize
  },
  posetedge/.style={draw=black!80, line width=0.6pt}
]
  \begin{scope}[shift={(-5.4, 1.35)}, scale=1.05]
    \coordinate (A) at (0.05, 1.65);
    \coordinate (D) at (-1.35, -0.35);
    \coordinate (C) at (0.65, -0.45);
    \coordinate (B) at (1.45, 0.00);
    \coordinate (E) at (-0.45, 0.08);
    \draw[gray!65, line width=0.9pt] (A) -- (E);
    \draw[gray!65, line width=0.9pt] (E) -- (B);
    \draw[gray!65, line width=0.9pt] (E) -- (D);
    \draw[black, line width=1.1pt, line join=round] (A) -- (D) -- (C) -- (B) -- (A) -- (C);
    \node[above=1pt] at (A) {$A$};
    \node[right=1pt] at (B) {$B$};
    \node[below=2pt] at (C) {$C$};
    \node[below left=0pt] at (D) {$D$};
    \node[above left=-1pt] at (E) {$E$};
    \node[above right=0pt] at (0.78, 0.85) {$f$};
    \node[right=0pt] at (0.36, 0.56) {$g$};
    \node[above left=0pt] at (-0.68, 0.68) {$h$};
    \node[right=0pt] at (-0.25, 0.82) {$j$};
    \node[above=0pt] at (0.58, 0.10) {$k$};
    \node[below right=-1pt] at (1.06, -0.22) {$l$};
    \node[below=1pt] at (-0.38, -0.40) {$m$};
    \node[above left=-1pt] at (-0.84, -0.20) {$n$};
  \end{scope}

  \begin{scope}[shift={(-5.4, -1.75)}, scale=1.05]
    \coordinate (A2) at (0.05, 1.65);
    \coordinate (D2) at (-1.35, -0.35);
    \coordinate (C2) at (0.65, -0.45);
    \coordinate (B2) at (1.45, 0.00);
    \fill[gray!14] (A2) -- (D2) -- (C2) -- cycle;
    \fill[gray!42] (A2) -- (C2) -- (B2) -- cycle;
    \draw[black, line width=1.1pt, line join=round] (A2) -- (D2) -- (C2) -- (B2) -- (A2) -- (C2);
    \node at (-0.15, 0.28) {$\boldsymbol{R}$};
    \node at (0.76, 0.20) {$\boldsymbol{Q}$};
    \draw[<-, line width=0.8pt] (0.78, 0.72) .. controls (1.02, 0.90) and (1.08, 1.10) .. (1.04, 1.24);
    \node[above=0pt] at (1.04, 1.24) {$\boldsymbol{P}$};
    \draw[<-, line width=0.8pt] (-0.70, 0.60) .. controls (-0.98, 0.76) and (-1.04, 0.96) .. (-1.00, 1.12);
    \node[above=0pt] at (-1.00, 1.12) {$\boldsymbol{S}$};
    \draw[<-, line width=0.8pt] (-0.42, -0.42) .. controls (-0.48, -0.64) and (-0.48, -0.78) .. (-0.40, -0.88);
    \node[right=1pt] at (-0.40, -0.84) {$\boldsymbol{T}$};
  \end{scope}

  \begin{scope}[shift={(0.2, 0)}]
    \node[posetnode] (Pi) at (1.35, 2.8) {$\Pi$};
    \node[posetnode] (P) at (-1.55, 1.45) {$\boldsymbol{P}$};
    \node[posetnode] (Q) at (-0.40, 1.45) {$\boldsymbol{Q}$};
    \node[posetnode] (R) at ( 0.75, 1.45) {$\boldsymbol{R}$};
    \node[posetnode] (S) at ( 1.90, 1.45) {$\boldsymbol{S}$};
    \node[posetnode] (T) at ( 3.65, 1.45) {$\boldsymbol{T}$};
    \node[posetnode] (f) at (-2.75, 0.0) {$f$};
    \node[posetnode] (g) at (-1.58, 0.0) {$g$};
    \node[posetnode] (h) at (-0.41, 0.0) {$h$};
    \node[posetnode] (j) at ( 0.76, 0.0) {$j$};
    \node[posetnode] (k) at ( 1.93, 0.0) {$k$};
    \node[posetnode] (l) at ( 3.10, 0.0) {$l$};
    \node[posetnode] (m) at ( 4.27, 0.0) {$m$};
    \node[posetnode] (n) at ( 5.44, 0.0) {$n$};
    \node[posetnode] (vA) at (-0.95, -1.45) {$A$};
    \node[posetnode] (vB) at ( 0.80, -1.45) {$B$};
    \node[posetnode] (vC) at ( 1.95, -1.45) {$C$};
    \node[posetnode] (vD) at ( 3.10, -1.45) {$D$};
    \node[posetnode] (vE) at ( 4.25, -1.45) {$E$};
    \node[posetnode] (empty) at (1.35, -2.8) {$\varnothing$};

    \foreach \X in {P,Q,R,S,T} {\draw[posetedge] (Pi) -- (\X);}
    \foreach \e in {f,j,k} {\draw[posetedge] (P) -- (\e);}
    \foreach \e in {f,g,l} {\draw[posetedge] (Q) -- (\e);}
    \foreach \e in {g,h,m} {\draw[posetedge] (R) -- (\e);}
    \foreach \e in {h,j,n} {\draw[posetedge] (S) -- (\e);}
    \foreach \e in {k,l,m,n} {\draw[posetedge] (T) -- (\e);}
    \foreach \v in {vA,vB} {\draw[posetedge] (f) -- (\v);}
    \foreach \v in {vA,vC} {\draw[posetedge] (g) -- (\v);}
    \foreach \v in {vA,vD} {\draw[posetedge] (h) -- (\v);}
    \foreach \v in {vA,vE} {\draw[posetedge] (j) -- (\v);}
    \foreach \v in {vB,vE} {\draw[posetedge] (k) -- (\v);}
    \foreach \v in {vB,vC} {\draw[posetedge] (l) -- (\v);}
    \foreach \v in {vC,vD} {\draw[posetedge] (m) -- (\v);}
    \foreach \v in {vD,vE} {\draw[posetedge] (n) -- (\v);}
    \foreach \v in {vA,vB,vC,vD,vE} {\draw[posetedge] (\v) -- (empty);}
  \end{scope}
\end{tikzpicture}
\caption{A square-based pyramid and the Hasse diagram of its face poset.}
\label{fig:pyramid-hasse}
\end{figure}
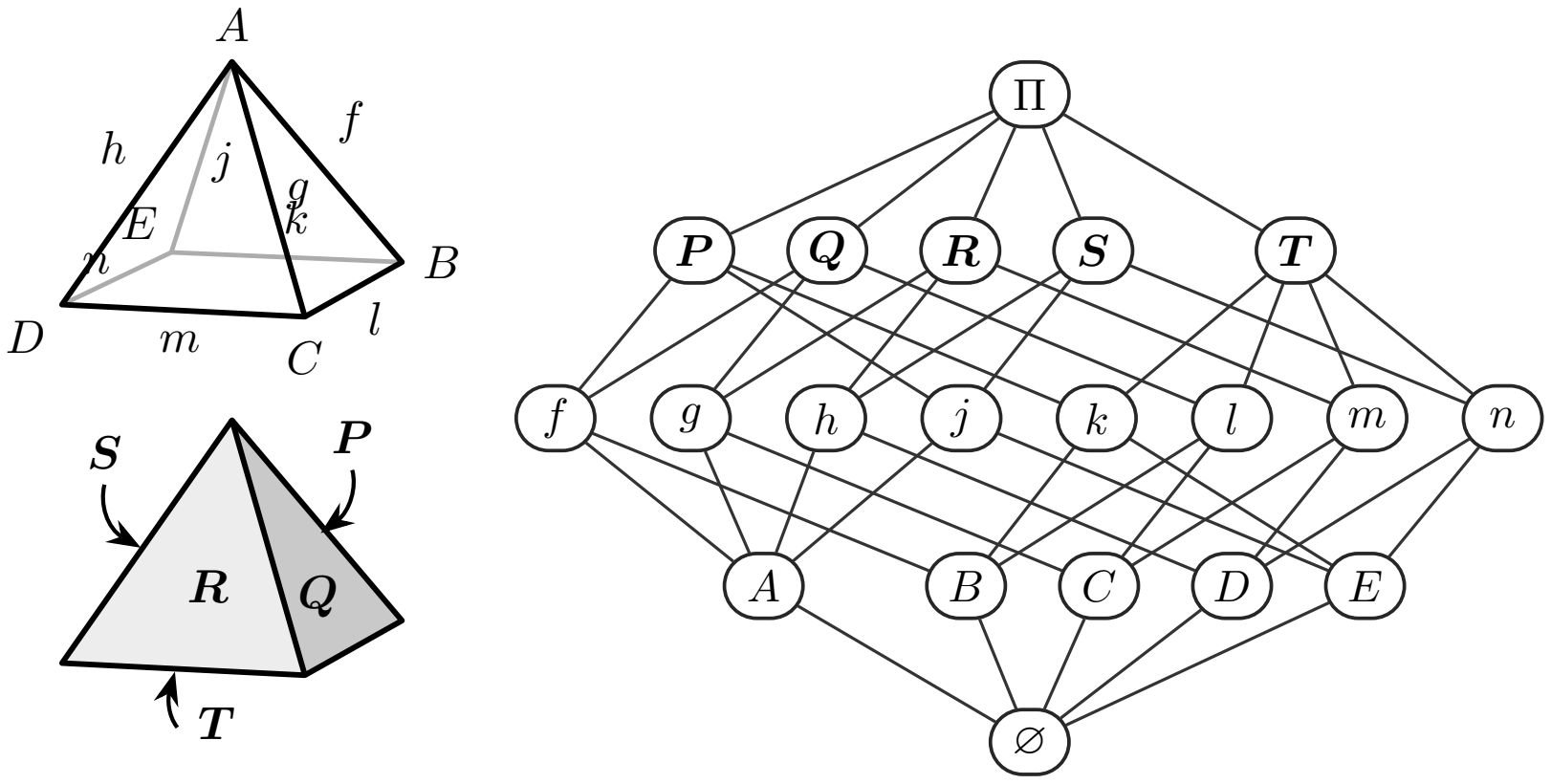

Maximal chains in $\mathcal{P}$ are called \emph{flags}, and each flag contains a face of every rank. Two flags are \emph{adjacent} (\emph{$j$-adjacent}) if they differ in exactly one face (their $j$-face, respectively). The poset $\mathcal{P}$ is required to be \emph{strongly flag-connected}, meaning that any two flags $\Phi$ and $\Psi$ can be joined by a sequence of successively adjacent flags, each containing $\Phi \cap \Psi$. Moreover, $\mathcal{P}$ satisfies the \emph{diamond condition}: whenever $F < E$ with $\rk(F) = j - 1$ and $\rk(E) = j + 1$ ($0 \le j \le n - 1$), there are precisely two $j$-faces $H$ with $F < H < E$. Consequently, for each $0 \le j \le n - 1$, every flag $\Phi$ has a unique $j$-adjacent flag $\Phi^j$. Whenever $|i - j| \ge 2$, the $i$- and $j$-adjacencies commute:
\begin{equation}\label{eq:comm-adj}
    (\Phi^i)^j = (\Phi^j)^i
\end{equation}
for every flag $\Phi$ of $\mathcal{P}$. For any two faces $F \le E$, the \emph{section} $E/F := \{H \in \mathcal{P} : F \le H \le E\}$ is itself a polytope of rank $\rk(E) - \rk(F) - 1$. Figure~\ref{fig:pyramid-hasse} illustrates the face poset of a square-based pyramid via its Hasse diagram. Throughout this paper we restrict attention to finite polytopes. Every finite $2$-polytope is the face poset of a $p$-gon ($p \ge 2$). If all faces of a polyhedron $\mathcal{P}$ are $r$-gons and all vertex-figures $F_3/F_0$ are $s$-gons, then $\mathcal{P}$ has \emph{Schl\"afli type} $\{r, s\}$.

The automorphism group $\Gamma(\mathcal{P})$ of order-preserving bijections of $\mathcal{P}$, acting on the left, acts freely on the flag set $\mathcal{F}(\mathcal{P})$ and commutes with adjacencies: $\gamma(\Phi^j) = (\gamma(\Phi))^j$ for all $\gamma \in \Gamma(\mathcal{P})$. A polytope $\mathcal{P}$ is \emph{regular} if $\Gamma(\mathcal{P})$ is transitive on $\mathcal{F}(\mathcal{P})$, and \emph{chiral} if $\Gamma(\mathcal{P})$ has two orbits on $\mathcal{F}(\mathcal{P})$ such that adjacent flags always lie in distinct orbits. Since all polytopes of rank $1$ or $2$ are regular, a chiral polytope has rank $n \ge 3$.

Let $\mathcal{P}$ be a chiral $n$-polytope and fix a base flag $\Phi = (F_{-1}, F_0, \dots, F_n)$. Then $\Gamma(\mathcal{P})$ is generated by the \emph{distinguished generators} $\sigma_1, \dots, \sigma_{n-1}$, uniquely defined by
\begin{equation}\label{eq:dist-gen}
    \sigma_i(\Phi) = (\Phi^{i-1})^i \qquad (1 \le i \le n - 1).
\end{equation}
Here $\sigma_i$ fixes all faces of $\Phi$ except $F_{i-1}$ and $F_i$, and cyclically permutes the faces in the rank-$2$ section $F_{i+1}/F_{i-2}$. As shown in \cite{SW1991}, these generators satisfy $\langle \sigma_i \rangle \cap \langle \sigma_{i+1} \rangle = \{1\}$ for $1 \le i \le n - 2$, and the products $w_{i,j} := \sigma_i \sigma_{i+1} \cdots \sigma_j$ satisfy
\begin{equation}\label{eq:wij}
    (\sigma_i \sigma_{i+1} \cdots \sigma_j)^2 = 1 \qquad (1 \le i < j \le n - 1).
\end{equation}
We record the elementary fact that none of the generators $\sigma_i$ themselves can be an involution.

\begin{lemma}[\cite{SW1991}]\label{lem:no-involution-gen}
Let $\mathcal{P}$ be a finite chiral $n$-polytope with distinguished generators $\sigma_1, \dots, \sigma_{n-1} \in \Gamma(\mathcal{P})$. Then $\ord(\sigma_k) \ge 3$ for every $1 \le k \le n - 1$. In particular, $\Gamma(\mathcal{P})$ cannot be abelian.
\end{lemma}

In rank $3$, a chiral polyhedron $\mathcal{P}$ is completely determined by its group $G = \Gamma(\mathcal{P})$ and its two distinguished generators $x := \sigma_1$ and $y := \sigma_2$. Replacing the base flag $\Phi$ by an adjacent flag (such as $\Phi^1$) replaces $(x, y)$ up to conjugacy by the enantiomorphic generating pair $(x^{-1}, y^{-1})$, which defines the same unoriented polyhedron. A \emph{duality} $d : \mathcal{P} \to \mathcal{P}'$ is an order-reversing bijection; on flags it satisfies $d(\Phi^i) = (d(\Phi))^{2-i}$ for $i = 0, 1, 2$. Combining Schulte and Weiss \cite[Theorems~1]{SW1991} with the rank-$3$ self-duality criteria of Hubard and Weiss \cite[Theorem~3.1 and~3.5]{HW2005} gives the following algebraic description of chiral polyhedra, which we use throughout the paper.

\begin{lemma}\label{lem:rank3-dict}
Let $G$ be a finite group and let $r, s \ge 3$.
\begin{enumerate}[label=(\alph*)]
    \item $G$ is isomorphic to the automorphism group $\Gamma(\mathcal{P})$ of a chiral polyhedron $\mathcal{P}$ of type $\{r, s\}$ if and only if $G$ is generated by an ordered pair $(x, y)$ satisfying
    \begin{equation}\label{eq:pair-conds}
        \ord(x) = r, \qquad \ord(y) = s, \qquad \ord(xy) = 2, \qquad \langle x \rangle \cap \langle y \rangle = \{1\},
    \end{equation}
    such that no group automorphism $\tau \in \Aut(G)$ satisfies $\tau(x) = x^{-1}$ and $\tau(y) = y^{-1}$. 
    
    If such an automorphism $\tau$ exists, then the associated polyhedron $\mathcal{P}(G; x, y)$ is directly regular of type $\{r, s\}$, with rotation subgroup $\Gamma^+(\mathcal{P}) \cong G$ of index $2$ in $\Gamma(\mathcal{P})$.
    \item Let $(x, y)$ and $(x', y')$ be generating pairs of $G$ satisfying the conditions in \emph{(a)}, with associated chiral polyhedra $\mathcal{P} = \mathcal{P}(G; x, y)$ and $\mathcal{P}' = \mathcal{P}(G; x', y')$. Then $\mathcal{P} \cong \mathcal{P}'$ if and only if there exists $\phi \in \Aut(G)$ mapping $(x, y)$ to $(x', y')$ or $((x')^{-1}, (y')^{-1})$. $\mathcal{P}$ is dual to $\mathcal{P}'$ if and only if there exists $\phi \in \Aut(G)$ mapping $(x, y)$ to $((y')^{-1}, (x')^{-1})$ or $(y', x')$.
    \item In particular, $\mathcal{P}(G; x, y)$ is properly self-dual if and only if $(\phi(x), \phi(y)) = (y^{-1}, x^{-1})$ for some $\phi \in \Aut(G)$, and improperly self-dual if and only if $(\phi(x), \phi(y)) = (y, x)$ for some $\phi \in \Aut(G)$.
\end{enumerate}
\end{lemma}

\section{Subgroups of \texorpdfstring{$\AGL(1, \F_q)$}{AGL(1, Fq)} and their Automorphisms}\label{sec3:subgroups}

Let $q = p^e$ be a prime power, with $p$ prime and $e \ge 1$. We write the one-dimensional affine group $\AGL(1, \F_q) = \F_q \rtimes \F_q^\times$ as the set of pairs $(t, \gamma)$ with $t \in \F_q$ and $\gamma \in \F_q^\times$, acting on $\F_q$ by $(t, \gamma) \cdot z = \gamma z + t$. Multiplication and inversion take the form
\[
    (t_1, \gamma_1)(t_2, \gamma_2) = (t_1 + \gamma_1 t_2,\, \gamma_1\gamma_2), \qquad (t, \gamma)^{-1} = (-\gamma^{-1}t,\, \gamma^{-1}).
\]
Note that $(t, \gamma)$ corresponds to the map denoted $\alpha(\gamma, t)$ in \cite{AngeloneSchulte2026}. Let $T := \F_q \times \{1\} \cong C_p^e$ be the translation subgroup of $\AGL(1, \F_q)$. Let $\pi : \AGL(1, \F_q) \to \F_q^\times$, $\pi(t, \gamma) = \gamma$, be the natural projection. The larger semilinear affine group $\AGammaL(1, \F_q) = \AGL(1, \F_q) \rtimes \Gal(\F_q/\F_p)$ has order $q(q - 1)e$ and consists of triples $(c, \lambda, \sigma)$ ($c \in \F_q$, $\lambda \in \F_q^\times$, $\sigma \in \Gal(\F_q/\F_p) \cong C_e$) acting on $\F_q$ via $(c, \lambda, \sigma) \cdot z = \lambda\sigma(z) + c$. Conjugation in $\AGammaL(1, \F_q)$ acts on $\AGL(1, \F_q)$ by
\begin{equation}\label{eq:agammal-conj}
    \Psi_{(c, \lambda, \sigma)}(t, \gamma) := (c, \lambda, \sigma)(t, \gamma)(c, \lambda, \sigma)^{-1} = \big(\lambda\sigma(t) + c(1 - \sigma(\gamma)),\, \sigma(\gamma)\big).
\end{equation}

We summarize the basic properties of elements and normal subgroups of $\AGL(1, \F_q)$.

\begin{lemma}\label{lem:agl-basics}
Let $q = p^e$ be a prime power.
\begin{enumerate}[label=(\alph*)]
    \item Every $(t, \gamma) \in \AGL(1, \F_q)$ with $\gamma \neq 1$ fixes the unique point $z_0 = t(1 - \gamma)^{-1} \in \F_q$. Moreover, it is conjugate via $(-z_0, 1) \in T$ to $(0, \gamma)$, and thus has order $\ord(\gamma) \mid (q - 1)$. No non-identity element of $\AGL(1, \F_q)$ fixes two distinct points of $\F_q$.
    \item If $p$ is odd, the involutions of $\AGL(1, \F_q)$ are the $q$ elements $(t, -1)$ ($t \in \F_q$). If $p = 2$, the involutions of $\AGL(1, \F_q)$ are the $2^e - 1$ non-identity translations $(t, 1)$ ($t \in \F_q^\times$).
    \item Every nontrivial normal subgroup $N \trianglelefteq \AGL(1, \F_q)$ contains $T$, and therefore has the form $N = \F_q \rtimes H$. Here $H$ is the unique subgroup of $\F_q^\times$ of order $m$ for some divisor $m$ of $q - 1$.
\end{enumerate}
\end{lemma}

\begin{proof}
For (a) and (b), note that $(t, 1)^k = (kt, 1)$, whereas for $\gamma \neq 1$ we have $(-z_0, 1)(t, \gamma)(z_0, 1) = (0, \gamma)$ with $z_0 = t(1 - \gamma)^{-1}$, and hence $(t, \gamma)^k = (t(\gamma^k - 1)/(\gamma - 1), \gamma^k)$ for all $k \ge 1$. Both assertions follow immediately, bearing in mind that $|\F_q^\times| = 2^e - 1$ is odd when $p = 2$.

For (c), let $N \trianglelefteq \AGL(1, \F_q)$ be a nontrivial normal subgroup and choose $(t, \gamma) \in N \setminus \{(0, 1)\}$. Since $N$ is normal in $\AGL(1, \F_q)$, it is closed under conjugation by elements of $\AGL(1, \F_q)$, and therefore contains every commutator $[g, (t, \gamma)] = g(t, \gamma)g^{-1}(t, \gamma)^{-1}$ with $g \in \AGL(1, \F_q)$. If $\gamma \neq 1$, then $1 - \gamma \in \F_q^\times$, and for each $c \in \F_q$ we have
\[
    [(c, 1), (t, \gamma)] = (c + t, \gamma)(-c, 1)(-\gamma^{-1}t, \gamma^{-1}) = \big(c(1 - \gamma),\, 1\big) \in N.
\]
As $c$ ranges over $\F_q$, the elements $c(1 - \gamma)$ exhaust $\F_q$, so $T \le N$. If instead $\gamma = 1$, then $t \neq 0$, and for every $\lambda \in \F_q^\times$ the conjugate $(0, \lambda)(t, 1)(0, \lambda^{-1}) = (\lambda t, 1)$ lies in $N$; these exhaust $T \setminus \{(0, 1)\}$, so again $T \le N$. Finally, since $T = \ker(\pi)$ and $\AGL(1, \F_q)/T \cong \F_q^\times$, the correspondence theorem gives $N = \pi^{-1}(H) = \F_q \rtimes H$, where $H := \pi(N) \le \F_q^\times$. Because $\F_q^\times$ is cyclic of order $q - 1$, $H$ is its unique subgroup of order $m := |H| \mid (q - 1)$.
\end{proof}

Combining Lemma~\ref{lem:no-involution-gen} with Lemma~\ref{lem:agl-basics}(b) rules out ranks $4$ and higher for all subgroups of $\AGL(1, \F_q)$.

\begin{proposition}\cite[Theorem~4.5(b)]{AngeloneSchulte2026}\label{prop:rank3-only}
Let $q = p^e$ be any prime power. No subgroup of $\AGL(1, \F_q)$ is isomorphic to the automorphism group of a chiral polytope of rank $n \ge 4$.
\end{proposition}

\begin{proof}
Suppose $\mathcal{P}$ is a chiral $n$-polytope with $n \ge 4$ and $\Gamma(\mathcal{P}) \le \AGL(1, \F_q)$, and let $\sigma_1, \dots, \sigma_{n-1}$ be its distinguished generators. Write $\alpha_i := \pi(\sigma_i) \in \F_q^\times$. By \eqref{eq:wij} and Lemma~\ref{lem:agl-basics}(b), every product $\sigma_i \cdots \sigma_j$ ($i < j$) has $\pi$-image $\varepsilon$, where $\varepsilon = -1$ if $p$ is odd and $\varepsilon = 1$ if $p = 2$. From $(i, j) = (1, 2)$, $(2, 3)$, and $(1, 3)$ we obtain
\[
    \alpha_1\alpha_2 = \varepsilon, \qquad \alpha_2\alpha_3 = \varepsilon, \qquad \alpha_1\alpha_2\alpha_3 = \varepsilon.
\]
Substituting the first relation into the third gives $\alpha_3 = 1$, and hence $\alpha_2 = \varepsilon$. By Lemma~\ref{lem:agl-basics}(b), this forces $\sigma_2$ to be an involution, contradicting Lemma~\ref{lem:no-involution-gen}.
\end{proof}

Next we show that any generating pair in $\AGL(1, \F_q)$ satisfying \eqref{eq:pair-conds} can be conjugated to a canonical form and generates the full translation group of a subfield.

\begin{lemma}\label{lem:subfield-gen}
Let $q = p^e$ be a prime power, and let $(x, y)$ be a pair of elements in $\AGL(1, \F_q)$ satisfying $\ord(x) \ge 3$, $\ord(y) \ge 3$, $\ord(xy) = 2$, and $\langle x \rangle \cap \langle y \rangle = \{1\}$.
\begin{enumerate}[label=(\alph*)]
    \item The pair $(x, y)$ is conjugate in $\AGL(1, \F_q)$ to a unique canonical pair $(x_\alpha, y_\alpha)$ given by
    \begin{equation}\label{eq:canon-pair}
        (x_\alpha, y_\alpha) :=
        \begin{cases}
            \big((1, \alpha),\, (0, -\alpha^{-1})\big) & \text{with } \alpha \in \F_q^\times \setminus \{1, -1\}, \text{ if } p \text{ is odd}, \\[4pt]
            \big((1, \alpha),\, (0, \alpha^{-1})\big) & \text{with } \alpha \in \F_q^\times \setminus \{1\}, \text{ if } p = 2.
        \end{cases}
    \end{equation}
    \item Conversely, for any $\alpha \in \F_q^\times \setminus \{1, -1\}$ ($p$ odd) or $\alpha \in \F_q^\times \setminus \{1\}$ ($p = 2$), the pair $(x_\alpha, y_\alpha)$ satisfies $\ord(x_\alpha y_\alpha) = 2$ and $\langle x_\alpha \rangle \cap \langle y_\alpha \rangle = \{1\}$, and generates the subgroup
    \begin{equation}\label{eq:subfield-id}
        \langle x_\alpha, y_\alpha \rangle =
        \begin{cases}
            \F_p[\alpha] \rtimes \langle \alpha, -1 \rangle & \text{if } p \text{ is odd}, \\[4pt]
            \F_2[\alpha] \rtimes \langle \alpha \rangle & \text{if } p = 2,
        \end{cases}
    \end{equation}
    where $\F_p[\alpha] \subseteq \F_q$ is the subfield generated over $\F_p$ by $\alpha$.
\end{enumerate}
\end{lemma}

\begin{proof}
(a) Write $x = (a, \alpha)$ and $y = (b, \beta)$. Since $\ord(xy) = 2$, Lemma~\ref{lem:agl-basics}(b) gives $\beta = -\alpha^{-1}$ when $p$ is odd, and $\beta = \alpha^{-1}$ when $p = 2$. Because $\ord(x), \ord(y) \ge 3$, neither $x$ nor $y$ can be an involution or lie in $T$ when $p = 2$, which excludes $\alpha \in \{1, -1\}$ for $p$ odd and $\alpha = 1$ for $p = 2$. In particular $\beta \neq 1$, so $y$ fixes a unique point $z_0=b(1-\beta)^{-1} \in \F_q$. Conjugating $(x, y)$ by $(-z_0, 1) \in T$ moves this fixed point to $0$, sending $y \mapsto (0, \beta)$ and $x \mapsto (a', \alpha)$ for some $a' \in \F_q$.

We claim that $a' \neq 0$. Indeed, if $a' = 0$, both $(0, \alpha)$ and $(0, \beta)$ would lie in the cyclic stabilizer $\{0\} \times \F_q^\times$. For $p = 2$ this would give $\langle x \rangle = \langle y \rangle \neq \{1\}$. For $p$ odd, either $\ord(\alpha)$ and $\ord(-\alpha^{-1})$ are both even, hence $\langle x \rangle$ and $\langle y \rangle$ share the involution $(0, -1)$; or $\ord(\alpha)$ is odd and thus $\ord(-\alpha^{-1}) = 2\ord(\alpha)$ and $(0, \alpha) = (0, -\alpha^{-1})^{-2} \in \langle y \rangle$. In every case $\langle x \rangle \cap \langle y \rangle = \{1\}$ would fail. Thus $a' \neq 0$, and conjugating further by $(0, (a')^{-1})$ carries $((a', \alpha), (0, \beta))$ to $(x_\alpha, y_\alpha)$. Uniqueness of $\alpha$ is clear because $\pi(x) = \alpha$ is invariant under conjugation in $\AGL(1, \F_q)$.

(b) Geometrically, $x_\alpha$ fixes $(1 - \alpha)^{-1} \neq 0$ while $y_\alpha$ fixes $0$, so $\langle x_\alpha \rangle \cap \langle y_\alpha \rangle = \{1\}$ by Lemma~\ref{lem:agl-basics}(a). And $x_\alpha y_\alpha$ equals $(1, -1)$ ($p$ odd) or $(1, 1)$ ($p = 2$), which is an involution. Let $L := \langle x_\alpha, y_\alpha \rangle$. Clearly $L$ lies inside the right-hand side of \eqref{eq:subfield-id}.

For the reverse inclusion we first consider the case when $p$ is odd. Set $\beta := -\alpha^{-1} \neq 1$, $s := \ord(\beta) \mid (q - 1)$, and $w := x_\alpha y_\alpha = (1, -1) \in L$. For each $m \ge 0$,
\[
    (y_\alpha^m w y_\alpha^{-m}) w = (0, \beta^m)(1, -1)(0, \beta^{-m})(1, -1) = (\beta^m - 1,\, 1) \in L \cap T.
\]
Since $\beta \neq 1$ and $\beta^s = 1$ in $\F_q$, we have $\sum_{m=0}^{s-1} \beta^m = 0$. Multiplying these $s$ translations in $T$ gives
\[
    \prod_{m=0}^{s-1} (\beta^m - 1,\, 1) = \left(\sum_{m=0}^{s-1} \beta^m - s,\, 1\right) = (-s,\, 1) \in L \cap T.
\]
Because $s \mid (p^e - 1)$, $s$ is coprime to $p$ and $-s$ is invertible in $\F_p$, so $(1, 1) \in L \cap T$. Multiplying $(\beta^m - 1, 1)$ by $(1, 1)$ then yields $(\beta^m, 1) \in L \cap T$ for all $m \ge 0$. As $L \cap T$ is closed under addition, it contains $\F_p[\beta] \times \{1\} = \F_p[\alpha] \times \{1\}$. Moreover, $(-1, 1)w = (0, -1) \in L$, which together with $y_\alpha = (0, -\alpha^{-1})$ generates $\{0\} \times \langle \alpha, -1 \rangle \le L$. Hence $L = \F_p[\alpha] \rtimes \langle \alpha, -1 \rangle$.

When $p = 2$, we already have $(1, 1) = x_\alpha y_\alpha \in L \cap T$, and conjugating $(1, 1)$ by $y_\alpha^{-m} = (0, \alpha^m)$ gives $(\alpha^m, 1) \in L \cap T$ for all $m \ge 0$, whence $L = \F_2[\alpha] \rtimes \langle \alpha \rangle$.
\end{proof}

To apply Lemma~\ref{lem:rank3-dict} to $G = \F_q \rtimes H$, we need its full group of automorphisms. Recall that for coprime integers $a$ and $m \ge 2$, $\ord_m(a)$ denotes the multiplicative order of $a$ modulo $m$. Note that if $H = \langle \gamma_0 \rangle \le \F_{p^e}^\times$ has order $m > 1$, then $[\F_p[H] : \F_p]$ is the least positive integer $d$ such that $\gamma_0^{p^d - 1} = 1$ (equivalently, $m \mid (p^d - 1)$), so $\F_p[H] = \F_{p^e}$ if and only if $\ord_m(p) = e$. When $H = \F_q^\times$, it is classical that $\Aut(\AGL(1, \F_q)) \cong \AGammaL(1, \F_q)$ \cite{AK1992}. The following lemma shows that the same holds for every normal subgroup $G = \F_q \rtimes H$ with $\F_p[H] = \F_q$.

\begin{lemma}\label{lem:aut-agammal}
Let $q = p^e$ be a prime power, let $m > 1$ divide $q - 1$ with $\ord_m(p) = e$, and let $G = \F_q \rtimes H \trianglelefteq \AGL(1, \F_q)$, where $H \le \F_q^\times$ has order $m$. Then conjugation in $\AGammaL(1, \F_q)$ induces an isomorphism
\begin{equation}\label{eq:Psi-iso}
    \Psi : \AGammaL(1, \F_q) \xrightarrow{\;\sim\;} \Aut(G), \qquad \Psi_{(c, \lambda, \sigma)}(t, \gamma) = \big(\lambda\sigma(t) + c(1 - \sigma(\gamma)),\, \sigma(\gamma)\big).
\end{equation}
In particular, every $\phi \in \Aut(G)$ satisfies $\pi(\phi(g)) = \sigma(\pi(g))$ ($g \in G$) for a unique $\sigma \in \Gal(\F_q/\F_p)$.
\end{lemma}
\begin{proof}
Because $H$ is the unique subgroup of $\F_q^\times$ of order $m$, it is preserved by every $\sigma \in \Gal(\F_q/\F_p)$. Together with \eqref{eq:agammal-conj}, this shows that $\Psi_{(c,\lambda,\sigma)}(G) = G$ for all $(c, \lambda, \sigma) \in \AGammaL(1, \F_q)$, so $G \trianglelefteq \AGammaL(1, \F_q)$ and $\Psi : \AGammaL(1, \F_q) \to \Aut(G)$ is a well-defined homomorphism.

Fix a generator $\gamma_0$ of $H$. The hypothesis $\ord_m(p) = e$ is equivalent to $\F_p[\gamma_0] = \F_q$. To check injectivity, suppose $(c, \lambda, \sigma) \in \ker(\Psi)$. Evaluating \eqref{eq:Psi-iso} at $(0, \gamma_0)$ yields $\sigma(\gamma_0) = \gamma_0$ and $c(1 - \sigma(\gamma_0)) = c(1 - \gamma_0) = 0$. Since $\gamma_0 \neq 1$, we obtain $c = 0$, and since $\sigma$ fixes $\gamma_0$ and $\F_p[\gamma_0] = \F_q$, we have $\sigma = \id_{\F_q}$. Evaluating \eqref{eq:Psi-iso} at $(1, 1)$ then gives $\lambda = 1$. Thus $\Psi$ is injective, whence $|\Aut(G)| \ge |\AGammaL(1, \F_q)| = q(q - 1)e$.

For the reverse inequality, let $\phi \in \Aut(G)$. Because $|T| = p^e$ is coprime to $|G/T| = m$, $T$ is the unique Sylow $p$-subgroup of $G$ and is therefore preserved by $\phi$. Since $T \cong (\F_q, +)$ is an elementary abelian $p$-group, the restriction of $\phi$ to $T$ has the form $\phi(t, 1) = (L(t), 1)$ for some $\F_p$-linear bijection $L : \F_q \to \F_q$. Likewise, for each $\gamma \in H$, we may write $\phi(0, \gamma) = (c_\gamma, \bar{\phi}(\gamma))$ with $c_\gamma \in \F_q$ and $\bar{\phi} \in \Aut(H)$. Applying $\phi$ to the conjugation identity $(0, \gamma)(t, 1)(0, \gamma)^{-1} = (\gamma t, 1)$ in $G$, and using that $T$ is abelian, gives
\[
    \big(L(\gamma t),\, 1\big) = (c_\gamma, \bar{\phi}(\gamma))(L(t), 1)(c_\gamma, \bar{\phi}(\gamma))^{-1} = \big(\bar{\phi}(\gamma)L(t),\, 1\big)
\]
for all $\gamma \in H$ and $t \in \F_q$, so $L(\gamma t) = \bar{\phi}(\gamma)L(t)$.

Set $\gamma_1 := \bar{\phi}(\gamma_0) \in H$. Since $L$ is a bijection with $L(0) = 0$, we have $\lambda := L(1) \in \F_q^\times$. Defining the $\F_p$-linear map $S : \F_q \to \F_q$ by $S(t) := \lambda^{-1}L(t)$, we have $S(1) = 1$ and $S(\gamma_0 t) = \lambda^{-1}L(\gamma_0 t) = \gamma_1 S(t)$ for all $t \in \F_q$. We then deduce that $S(\gamma_0^r) = \gamma_1^r$ for all $r \ge 0$. Let $\mu(X) = \sum_{r=0}^{e} a_r X^r \in \F_p[X]$ be the minimal polynomial of $\gamma_0$ over $\F_p$, which has degree $e$ because $\F_p[\gamma_0] = \F_q$. By $\F_p$-linearity of $S$,
\[
    \mu(\gamma_1) = \sum_{r=0}^{e} a_r \gamma_1^r = \sum_{r=0}^{e} a_r S(\gamma_0^r) = S\big(\mu(\gamma_0)\big) = S(0) = 0.
\]
Hence $\gamma_1$ is a root of $\mu(X)$ in $\F_q$, leaving at most $e$ possibilities for $\gamma_1$.

Finally, the subgroup $\langle (1, 1), (0, \gamma_0) \rangle \le G$ contains $(0, \gamma_0^r)(1, 1)(0, \gamma_0^{-r}) = (\gamma_0^r, 1)$ for all $r \ge 0$, and therefore contains $\F_p[\gamma_0] \times \{1\} = T$ as well as $\{0\} \times H$; thus $G = \langle (1, 1), (0, \gamma_0) \rangle$. Since $\phi(1, 1) = (\lambda, 1)$ and $\phi(0, \gamma_0) = (c_{\gamma_0}, \gamma_1)$, the automorphism $\phi$ is uniquely determined by the triple $(\lambda, c_{\gamma_0}, \gamma_1)$, which has at most $(q - 1)qe$ choices. Consequently $|\Aut(G)| \le q(q - 1)e$, so $\Psi$ is an isomorphism. The final assertion then follows immediately from \eqref{eq:Psi-iso}.
\end{proof}

\section{Odd Characteristic}\label{sec4:odd}

Throughout this section, let $p$ be an odd prime and $q = p^e$ ($e \ge 1$). If $N = \F_q \rtimes H \trianglelefteq \AGL(1, \F_q)$ is the automorphism group of a chiral polyhedron, then $N$ is non-abelian and contains an involution. In particular, $|H|$ must be even. Moreover $|H| \neq 2$, because for $H = \{1, -1\}$ every involution-product pair $(x, y)$ in $\F_q \rtimes \{1, -1\}$ has $\pi(x) = -1$ or $\pi(y) = -1$, making one of $x, y$ an involution and violating Lemma~\ref{lem:no-involution-gen}. Thus $|H| = 2k$ for some $k \ge 2$ with $2k \mid (p^e - 1)$.

\begin{theorem}\label{thm:odd-exist}
Let $p$ be an odd prime, let $e \ge 1$ and $k \ge 2$ with $2k \mid (p^e - 1)$, and let $G = \F_{p^e} \rtimes H \cong C_p^e \rtimes C_{2k}$ be the normal subgroup of $\AGL(1, \F_{p^e})$ of order $2kp^e$.
\begin{enumerate}[label=(\alph*)]
    \item $G$ is the automorphism group of a chiral polytope $\mathcal{P}$ if and only if
    \begin{equation}\label{eq:odd-crit}
        \ord_{2k}(p) = e \qquad \text{and} \qquad -1 \notin \langle p \rangle \pmod{2k}.
    \end{equation}
    \item Whenever \eqref{eq:odd-crit} holds, $\mathcal{P}$ is a polyhedron of Schl\"afli type $\{2k, 2k\}$ if $k$ is even, and of type $\{k, 2k\}$ or $\{2k, k\}$ if $k$ is odd.
    \item If $\ord_{2k}(p) = e$ and $-1 \in \langle p \rangle \pmod{2k}$, then $G$ admits no chiral polytopes, and every polyhedron with rotation subgroup $G$ is directly regular with full automorphism group isomorphic to $G \rtimes C_2 \le \AGammaL(1, \F_{p^e})$.
\end{enumerate}
\end{theorem}

\begin{proof}
By Proposition~\ref{prop:rank3-only}, any chiral polytope with group $G$ has rank $3$. By Lemmas~\ref{lem:rank3-dict}(a) and~\ref{lem:subfield-gen}(a), any generating pair $(x, y)$ of $G$ satisfying \eqref{eq:pair-conds} is conjugate in $\AGL(1, \F_{p^e})$ (which normalizes $G$) to $(x_\alpha, y_\alpha) = ((1, \alpha), (0, -\alpha^{-1}))$ for some $\alpha \in H \setminus \{1, -1\}$. By Lemma~\ref{lem:subfield-gen}(b), $\langle x_\alpha, y_\alpha \rangle = \F_p[\alpha] \rtimes \langle \alpha, -1 \rangle$. Comparing orders with $|G| = 2kp^e$, we see that $\langle x_\alpha, y_\alpha \rangle = G$ if and only if $\langle \alpha, -1 \rangle = H$ and $\F_p[\alpha] = \F_{p^e}$. Since $-1 \in \F_p$, the equality $\langle \alpha, -1 \rangle = H$ implies $\F_p[\alpha] = \F_p[H]$, which has degree $\ord_{2k}(p)$ over $\F_p$. Hence $G$ admits a generating pair satisfying \eqref{eq:pair-conds} if and only if $\ord_{2k}(p) = e$ and $\alpha$ lies in
\begin{equation}\label{eq:SH-odd}
    S(H) := \{\alpha \in H : \langle \alpha, -1 \rangle = H\} \subseteq H \setminus \{1, -1\}.
\end{equation}

We next find $S(H)$ and the orders $\ord(x_\alpha) = \ord(\alpha)$ and $\ord(y_\alpha) = \ord(-\alpha^{-1})$. If $k$ is even, then $4 \mid 2k$, so $-1$ lies in the unique maximal subgroup of index $2$ in $H \cong C_{2k}$; thus $\langle \alpha, -1 \rangle = H$ requires $\ord(\alpha) = 2k$. Writing $-1 = \alpha^k$ gives $-\alpha^{-1} = \alpha^{k-1}$, which also has order $2k$ since $\gcd(k - 1, 2k) = 1$. Hence $|S(H)| = \varphi(2k)$ and $(x_\alpha, y_\alpha)$ has type $\{2k, 2k\}$. If $k$ is odd, then $H \cong C_2 \times C_k$ and multiplication by $-1$ swaps elements of order $k$ with elements of order $2k$, so $\alpha \in S(H)$ if and only if $\ord(\alpha) \in \{k, 2k\}$; this gives types $\{k, 2k\}$ and $\{2k, k\}$, with $|S(H)| = \varphi(k) + \varphi(2k) = 2\varphi(k)$. In both cases $S(H)$ is non-empty since $k \ge 2$.

Assume now that $\ord_{2k}(p) = e$, so $\Aut(G) \cong \AGammaL(1, \F_{p^e})$ by Lemma~\ref{lem:aut-agammal}, and take $\alpha \in S(H)$. Observe that $x_\alpha^{-1} = (-\alpha^{-1}, \alpha^{-1})$ and $y_\alpha^{-1} = (0, -\alpha)$. If $\tau \in \Aut(G)$ satisfies $\tau(x_\alpha) = x_\alpha^{-1}$ and $\tau(y_\alpha) = y_\alpha^{-1}$, then Lemma~\ref{lem:aut-agammal} gives $\alpha^{p^j} = \alpha^{-1}$ for some $0 \le j < e$, so $p^j \equiv -1 \pmod{\ord(\alpha)}$. When $\ord(\alpha) = 2k$ this says $p^j \equiv -1 \pmod{2k}$; when $k$ is odd and $\ord(\alpha) = k$, the congruence $p^j \equiv -1 \pmod 2$ holds automatically since $p$ is odd, so $p^j \equiv -1 \pmod k$ is again equivalent to $p^j \equiv -1 \pmod{2k}$. Thus $-1 \in \langle p \rangle \pmod{2k}$.

Conversely, if $p^j \equiv -1 \pmod{2k}$ for some $0 \le j < e$, let $\sigma \in \Gal(\F_{p^e}/\F_p)$ be $\sigma(z) = z^{p^j}$. For any $\alpha \in S(H)$ we have $\ord(\alpha) \mid 2k$, whence $\sigma(\alpha) = \alpha^{-1}$ and $\sigma(-\alpha^{-1}) = -\alpha$. By \eqref{eq:Psi-iso}, the map $\Psi_{(0, -\alpha^{-1}, \sigma)} \in \Aut(G)$ sends $(1, \alpha) \mapsto (-\alpha^{-1}, \alpha^{-1}) = x_\alpha^{-1}$ and $(0, -\alpha^{-1}) \mapsto (0, -\alpha) = y_\alpha^{-1}$. Moreover, $2k \ge 4$ and $p^j \equiv -1 \pmod{2k}$ force $e$ to be even and $j = e/2$, so $(0, -\alpha^{-1}, \sigma)$ is an involution in $\AGammaL(1, \F_{p^e})$ and $\mathcal{P}(G; x_\alpha, y_\alpha)$ is directly regular with full group $\langle G, (0, -\alpha^{-1}, \sigma) \rangle \cong G \rtimes C_2$, which recovers \cite[Theorem~4.4]{AngeloneSchulte2026} when $\F_p[H] = \F_{p^e}$. Applying Lemma~\ref{lem:rank3-dict}(a) completes the proof.
\end{proof}

Theorem~\ref{thm:odd-exist} and Lemma~\ref{lem:subfield-gen} settle the chirality question of Angelone and Schulte \cite{AngeloneSchulte2026} for all polyhedra $\mathcal{P}(a_0, b_0, c_0)$ constructed in \cite[Theorem~4.1]{AngeloneSchulte2026}. Recall that for an odd prime power $q = p^l \neq 3$, their construction takes $a_0 \in \F_q^\times \setminus \{1, -1\}$ and $b_0, c_0 \in \F_q$ with $g_0 := c_0 - 2b_0/(1 - a_0) \neq 0$, and sets (in our pair notation $(t, \gamma)$ for $z \mapsto \gamma z + t$)
\[
    \sigma_2 = (b_0, a_0), \qquad \tau = (c_0, -1), \qquad \sigma_1 = \tau\sigma_2^{-1} = (c_0 + a_0^{-1}b_0,\, -a_0^{-1}).
\]

\begin{corollary}\label{cor:AS-criterion}
Let $q = p^l \neq 3$ be an odd prime power, let $a_0, b_0, c_0$ and $\Gamma = \langle \sigma_1, \sigma_2 \rangle \le \AGL(1, \F_q)$ be as above, and put $2k := |\langle a_0, -1 \rangle| = \mathrm{lcm}(\ord(a_0), 2)$ and $e' := \ord_{2k}(p) \mid l$. Then $\Gamma$ is conjugate in $\AGL(1, \F_q)$ to $\F_{p^{e'}} \rtimes C_{2k}$, its translation subgroup is $T \cap \Gamma = g_0\F_p[a_0] \times \{1\} \cong C_p^{e'}$, and $\mathcal{P}(a_0, b_0, c_0)$ is regular if and only if $-1 \in \langle p \rangle \pmod{\ord(a_0)}$ (or equivalently, $\ord(a_0) \mid (p^m + 1)$ for some $m \ge 1$), and chiral otherwise.
\end{corollary}

\begin{proof}
Set $c := -g_0^{-1}b_0(1 - a_0)^{-1}$ and $\lambda := g_0^{-1}$. By \eqref{eq:agammal-conj}, conjugating in $\AGL(1, \F_q)$ by $(c, \lambda)$ sends $\sigma_2 \mapsto (0, a_0)$ and $\tau \mapsto (1, -1)$, and hence sends $\sigma_1 \mapsto (1, -a_0^{-1})$. With $\alpha := -a_0^{-1}$, this image is $(x_\alpha, y_\alpha)$, so Lemma~\ref{lem:subfield-gen}(b) gives $(c, \lambda)\Gamma(c, \lambda)^{-1} = \F_p[a_0] \rtimes \langle a_0, -1 \rangle = \F_{p^{e'}} \rtimes C_{2k}$ and $T \cap \Gamma = g_0\F_p[a_0] \times \{1\}$. By Theorem~\ref{thm:odd-exist}, $\mathcal{P}(a_0, b_0, c_0)$ is regular if and only if $-1 \in \langle p \rangle \pmod{2k}$, which is equivalent to $-1 \in \langle p \rangle \pmod{\ord(a_0)}$ because $p^m \equiv -1 \pmod 2$ holds for every $m \ge 0$.
\end{proof}

When $l$ is even, $\mathcal{P}(a_0, b_0, c_0)$ is regular whenever $a_0^{p^{l/2} + 1} = 1$, corresponding to the single exponent $m = l/2$ in Corollary~\ref{cor:AS-criterion}. When $l \equiv 2 \pmod 4$, every even divisor $e'$ of $l$ has $(l/2)/(e'/2)$ odd, so $(p^{e'/2} + 1) \mid (p^{l/2} + 1)$ and their condition is also necessary. When $4 \mid l$, however, regular polyhedra arise that are not detected by involutions of $\AGammaL(1, \F_{p^l})$. For example, let $p \ge 3$ be any odd prime, take $q = p^4$ ($l = 4$), and choose $a_0 \in \F_{p^4}^\times$ of order $p + 1 \ge 4$ together with any $b_0, c_0 \in \F_{p^4}$ satisfying $c_0 \neq 2b_0/(1 - a_0)$. Since $a_0^{p+1} = 1$, we have $a_0^{p^2} = a_0$ and hence
\[
    a_0^{p^{l/2} + 1} = a_0^{p^2 + 1} = a_0^2 \neq 1,
\]
so \cite[Theorem~4.4]{AngeloneSchulte2026} does not apply. Yet $p^1 \equiv -1 \pmod{p + 1}$, so Corollary~\ref{cor:AS-criterion} shows that $\Gamma$ is conjugate in $\AGL(1, \F_{p^4})$ (even for $b_0, c_0 \notin \F_{p^2}$) to $\F_{p^2} \rtimes C_{p+1}$, and $\mathcal{P}(a_0, b_0, c_0)$ is regular via the Frobenius involution $z \mapsto z^p$ of $\F_{p^2}$. In the smallest instance $p = 3$, $q = 81$, $\ord(a_0) = 4$, one obtains the regular toroidal map $\{4, 4\}_{(3,0)}$ with $|\Gamma| = 36$ and full automorphism group of order $72$; for $p = 7$, $q = 2401$, $\ord(a_0) = 8$, one obtains a regular map of type $\{8, 8\}$ and genus $50$, with $|\Gamma| = 392$ and full automorphism group of order $784$.

We now determine the self-duality behavior and the number of isomorphism and duality classes for $G = \F_{p^e} \rtimes C_{2k}$.

\begin{theorem}\label{thm:odd-duality}
Let $p$ be an odd prime, let $e \ge 1$ and $k \ge 2$ satisfy $2k \mid (p^e - 1)$, $\ord_{2k}(p) = e$, and $-1 \notin \langle p \rangle \pmod{2k}$, and let $G = \F_{p^e} \rtimes C_{2k} \trianglelefteq \AGL(1, \F_{p^e})$.
\begin{enumerate}[label=(\alph*)]
    \item A chiral polyhedron $\mathcal{P}$ with $\Gamma(\mathcal{P}) \cong G$ is properly self-dual if and only if $k$ is even and $k + 1 \in \langle p \rangle \pmod{2k}$; it is improperly self-dual if and only if $k$ is even and $k - 1 \in \langle p \rangle \pmod{2k}$; and it is non-self-dual in all remaining cases.
    \item The number of chiral polyhedra with automorphism group isomorphic to $G$, up to isomorphism, is
    \begin{equation}\label{eq:odd-niso}
        N_{\mathrm{iso}}(p, e, k) =
        \begin{cases}
            \dfrac{\varphi(2k)}{2e} & \text{if } k \text{ is even}, \\[10pt]
            \dfrac{\varphi(k)}{e} & \text{if } k \text{ is odd}.
        \end{cases}
    \end{equation}
    Up to isomorphism and duality, the number of such chiral polyhedra is $N_{\mathrm{iso}}(p, e, k)$ in the self-dual cases of \emph{(a)}, and $\frac{1}{2}N_{\mathrm{iso}}(p, e, k)$ in the non-self-dual cases.
\end{enumerate}
\end{theorem}

\begin{proof}
Every admissible generating pair of $G$ lies in the $\Aut(G)$-orbit of $(x_\alpha, y_\alpha)$ for some $\alpha \in S(H)$, where $S(H)$ is defined in \eqref{eq:SH-odd}. For $\alpha, \alpha' \in S(H)$, Lemma~\ref{lem:aut-agammal} shows that $\phi(x_\alpha) = x_{\alpha'}$ for some $\phi \in \Aut(G)$ only if $\alpha' = \sigma(\alpha)$ for some $\sigma \in \Gal(\F_{p^e}/\F_p)$. Conversely, if $\alpha' = \sigma(\alpha)$, then $\Psi_{(0, 1, \sigma)}$ maps $(x_\alpha, y_\alpha)$ to $(x_{\alpha'}, y_{\alpha'})$. Thus two canonical pairs lie in the same $\Aut(G)$-orbit precisely when their parameters lie in the same Galois orbit $\mathcal{O}_\alpha := \{\alpha^{p^j} : 0 \le j < e\} \subseteq S(H)$.

Note that $\Gal(\F_{p^e}/\F_p) \cong C_e$ acts freely on $S(H)$: indeed, $\alpha^{p^j} = \alpha$ means $\ord(\alpha) \mid (p^j - 1)$, and since $\ord(\alpha) \in \{k, 2k\}$ and $2 \mid (p^j - 1)$ for every $j \ge 0$, this is equivalent to $2k \mid (p^j - 1)$, hence to $e \mid j$. The set $\overline{S}(H)$ of Galois orbits in $S(H)$ therefore has cardinality $|S(H)|/e$.

For any $\alpha \in S(H)$, we have $\alpha \neq \pm 1$, so $\alpha + 1$ and $\alpha - 1$ are nonzero in $\F_{p^e}$. Using \eqref{eq:Psi-iso}, one checks directly that the enantiomorphic pair $(x_\alpha^{-1}, y_\alpha^{-1})$, the proper-dual pair $(y_\alpha^{-1}, x_\alpha^{-1})$, and the improper-dual pair $(y_\alpha, x_\alpha)$ are carried to canonical pairs by automorphisms in $\AGL(1, \F_{p^e}) \le \Aut(G)$:
\begin{align*}
    \Psi_{(0,\, -\alpha,\, \id)}(x_\alpha^{-1}, y_\alpha^{-1}) &= (x_{\alpha^{-1}}, y_{\alpha^{-1}}), \\
    \Psi_{\left(\frac{1}{\alpha+1},\, \frac{\alpha-1}{\alpha+1},\, \id\right)}(y_\alpha^{-1}, x_\alpha^{-1}) &= (x_{-\alpha}, y_{-\alpha}), \\
    \Psi_{\left(\frac{\alpha}{\alpha+1},\, \frac{\alpha(\alpha-1)}{\alpha+1},\, \id\right)}(y_\alpha, x_\alpha) &= (x_{-\alpha^{-1}}, y_{-\alpha^{-1}}).
\end{align*}
On $\overline{S}(H)$, these three operations induce the Klein four-group $\Delta = \{\id, R, D, D \circ R\}$ defined by
\[
    R(\mathcal{O}_\alpha) = \mathcal{O}_{\alpha^{-1}}, \qquad D(\mathcal{O}_\alpha) = \mathcal{O}_{-\alpha}, \qquad (D \circ R)(\mathcal{O}_\alpha) = \mathcal{O}_{-\alpha^{-1}}.
\]
By Lemma~\ref{lem:rank3-dict}(b)--(c), the $\langle R \rangle$-orbits on $\overline{S}(H)$ correspond to isomorphism classes, the $\Delta$-orbits correspond to isomorphism-and-duality classes, and $\mathcal{P}(G; x_\alpha, y_\alpha)$ is properly or improperly self-dual according as $\mathcal{O}_\alpha$ is fixed by $D$ or by $D \circ R$.

A Galois orbit $\mathcal{O}_\alpha$ is fixed by $R$ if and only if $\alpha^{-1} = \alpha^{p^j}$ for some $0 \le j < e$, which means $-1 \in \langle p \rangle \pmod{2k}$ and is excluded by assumption. Thus $R$ has no fixed points on $\overline{S}(H)$, and the number of isomorphism classes is $|\overline{S}(H)|/2 = |S(H)|/(2e)$, giving \eqref{eq:odd-niso} from $|S(H)| = \varphi(2k)$ ($k$ even) and $|S(H)| = 2\varphi(k)$ ($k$ odd).

Next, $D(\mathcal{O}_\alpha) = \mathcal{O}_\alpha$ holds if and only if $-\alpha = \alpha^{p^j}$, that is, $\alpha^{p^j - 1} = -1$ for some $0 \le j < e$. When $k$ is odd, this is impossible: either $\ord(\alpha) = k$ is odd (so $-1 \notin \langle \alpha \rangle$), or $\ord(\alpha) = 2k$ with $-1 = \alpha^k$ (requiring $p^j - 1 \equiv k \pmod{2k}$, whereas $p^j - 1$ is even and $k$ is odd). When $k$ is even, every $\alpha \in S(H)$ has order $2k$ and satisfies $-1 = \alpha^k$, so $\alpha^{p^j - 1} = -1$ becomes $p^j \equiv k + 1 \pmod{2k}$. Similarly, $(D \circ R)(\mathcal{O}_\alpha) = \mathcal{O}_\alpha$ means $\alpha^{p^j + 1} = -1$ for some $0 \le j < e$, which fails for $k$ odd and reduces to $p^j \equiv k - 1 \pmod{2k}$ for $k$ even. Note that if $k = 2m$ is even, then $(k + 1)(k - 1) = 4m^2 - 1 \equiv -1 \pmod{2k}$, so $-1 \notin \langle p \rangle \pmod{2k}$ prevents $k + 1$ and $k - 1$ from both lying in $\langle p \rangle \pmod{2k}$. In the two self-dual cases we have $D = \id$ or $D = R$ on $\overline{S}(H)$, so $\Delta$-orbits coincide with $\langle R \rangle$-orbits; in the non-self-dual case $\Delta$ acts freely on $\overline{S}(H)$, halving the count.
\end{proof}

When $e = 1$ ($G = \F_p \rtimes C_{2k}$ with $2k \mid (p - 1)$ and $k \ge 2$), we have $\langle p \rangle = \{1\} \pmod{2k}$, so \eqref{eq:odd-crit} always holds, $k + 1 \equiv 1 \pmod{2k}$ never holds, and $k - 1 \equiv 1 \pmod{2k}$ holds only for $k = 2$. For $e \ge 2$, all three self-duality types appear in infinite families: for instance, $\F_{p^2} \rtimes C_{2(p-1)}$ ($p \equiv 1 \pmod 4$) is always chiral and properly self-dual since $k = p - 1$ is even and $k + 1 = p$, whereas $\F_{p^2} \rtimes C_{2(p+1)}$ ($p \equiv 3 \pmod 4$) is always chiral and improperly self-dual since $k = p + 1$ is even and $k - 1 = p$.

For the full group $\AGL(1, \F_q)$ ($q = p^e \ge 5$ odd, $2k = p^e - 1$), we have $\ord_{p^e - 1}(p) = e$, and $p^j \equiv -1 \pmod{p^e - 1}$ ($0 \le j < e$) cannot occur because $p^j + 1 \le p^{e-1} + 1 < p^e - 1$ for $p^e \ge 5$. Thus Theorems~\ref{thm:odd-exist} and~\ref{thm:odd-duality} recover the existence and types of \cite[Theorem~4.3]{AngeloneSchulte2026} and add their self-duality and enumeration.

\begin{corollary}\label{cor:full-odd}
Let $q = p^e \ge 5$ be an odd prime power. Every chiral polyhedron with automorphism group $\AGL(1, \F_q)$ is improperly self-dual if $q \in \{5, 9\}$, and non-self-dual if $q > 9$ (none is properly self-dual). The number of isomorphism classes is $\varphi(q - 1)/(2e)$ when $q \equiv 1 \pmod 4$ and $\varphi((q - 1)/2)/e$ when $q \equiv 3 \pmod 4$; up to isomorphism and duality, the count is $1$ for $q \in \{5, 9\}$, $\varphi(q - 1)/(4e)$ for $q > 9$ with $q \equiv 1 \pmod 4$, and $\varphi((q - 1)/2)/(2e)$ for $q \equiv 3 \pmod 4$.
\end{corollary}

\begin{proof}
If $q \equiv 3 \pmod 4$, then $k = (p^e - 1)/2$ is odd and non-self-duality follows from Theorem~\ref{thm:odd-duality}(a). Suppose $q \equiv 1 \pmod 4$, so $k = (p^e - 1)/2$ is even. For $0 \le j < e$, we have $1 \le p^j \le p^{e-1} < (p^e + 1)/2 = k + 1 < p^e - 1$ (since $p \ge 3$), so $k + 1 \notin \langle p \rangle \pmod{p^e - 1}$. Meanwhile, $0 < (p^e - 3)/2 = k - 1 < p^e - 1$, so $p^j \equiv k - 1 \pmod{p^e - 1}$ holds if and only if $2p^j = p^e - 3$. For $j = 0$ this gives $q = 5$; for $j \ge 1$, divisibility by $p$ forces $p = 3$ and $3^e - 2 \cdot 3^j = 3$, giving $j = 1$ and $q = 9$.
\end{proof}

\section{Characteristic \texorpdfstring{$2$}{2} and Small Examples}\label{seec5:two}

Now let $q = 2^e$ ($e \ge 1$). In characteristic $2$, subtraction coincides with addition on $\F_q$, so $(t, \gamma)^{-1} = (\gamma^{-1}t, \gamma^{-1})$ and $1 - \sigma(\gamma) = 1 + \sigma(\gamma)$ in \eqref{eq:Psi-iso}. By Lemma~\ref{lem:agl-basics}(c) and Lemma~\ref{lem:no-involution-gen}, the abelian normal subgroups $\{1\}$ and $T \cong C_2^e$ of $\AGL(1, \F_{2^e})$ cannot occur as automorphism groups of chiral polytopes, while every non-abelian normal subgroup has the form $G = \F_{2^e} \rtimes H \cong C_2^e \rtimes C_d$ for a divisor $d > 1$ of $2^e - 1$.

\begin{theorem}\label{thm:even}
Let $e \ge 1$, let $d > 1$ divide $2^e - 1$, and let $G = \F_{2^e} \rtimes H \cong C_2^e \rtimes C_d$ be the normal subgroup of $\AGL(1, \F_{2^e})$ of order $2^e d$.
\begin{enumerate}[label=(\alph*)]
    \item $G$ is the automorphism group of a chiral polytope $\mathcal{P}$ if and only if
    \begin{equation}\label{eq:even-crit}
        \ord_d(2) = e \qquad \text{and} \qquad -1 \notin \langle 2 \rangle \pmod d.
    \end{equation}
    \item Whenever \eqref{eq:even-crit} holds, $\mathcal{P}$ is a properly self-dual polyhedron of Schl\"afli type $\{d, d\}$, and there are precisely $\varphi(d)/(2e)$ isomorphism classes (and hence $\varphi(d)/(2e)$ classes up to isomorphism and duality).
\end{enumerate}
\end{theorem}

\begin{proof}
By Proposition~\ref{prop:rank3-only}, any chiral polytope with group $G$ has rank $3$. By Lemmas~\ref{lem:rank3-dict}(a) and~\ref{lem:subfield-gen}, any generating pair of $G$ satisfying \eqref{eq:pair-conds} is conjugate in $\AGL(1, \F_{2^e})$ to $(x_\alpha, y_\alpha) = ((1, \alpha), (0, \alpha^{-1}))$ for some $\alpha \in H \setminus \{1\}$, generating $\F_2[\alpha] \rtimes \langle \alpha \rangle$. Comparing orders with $|G| = 2^e d$ shows that $\langle x_\alpha, y_\alpha \rangle = G$ if and only if $\ord(\alpha) = d$ and $[\F_2[\alpha] : \F_2] = \ord_d(2) = e$. Thus generating pairs satisfying \eqref{eq:pair-conds} exist if and only if $\ord_d(2) = e$ and $\alpha \in S(H) := \{\alpha \in H : \ord(\alpha) = d\}$, in which case $|S(H)| = \varphi(d)$ and $\ord(x_\alpha) = \ord(y_\alpha) = d$.

Assume $\ord_d(2) = e$, so $\Aut(G) \cong \AGammaL(1, \F_{2^e})$ by Lemma~\ref{lem:aut-agammal}. In $G$ we have $x_\alpha^{-1} = (\alpha^{-1}, \alpha^{-1})$ and $y_\alpha^{-1} = (0, \alpha)$. If $\tau \in \Aut(G)$ inverts both $x_\alpha$ and $y_\alpha$, projecting via $\pi$ gives $\alpha^{2^j} = \alpha^{-1}$ for some $0 \le j < e$, whence $2^j \equiv -1 \pmod d$. Conversely, if $2^j \equiv -1 \pmod d$ ($0 \le j < e$), then $\sigma(z) := z^{2^j}$ satisfies $\sigma(\alpha) = \alpha^{-1}$, and $\Psi_{(0, \alpha^{-1}, \sigma)}$ maps $(x_\alpha, y_\alpha) \mapsto (x_\alpha^{-1}, y_\alpha^{-1})$. This proves (a).

Assume \eqref{eq:even-crit} holds, and let $\alpha \in S(H)$. The involutory translation $t_\alpha := ((1 + \alpha)^{-1}, 1)$ lies in $T \le G$, and conjugating $(x_\alpha, y_\alpha)$ by $t_\alpha$ gives
\[
    t_\alpha x_\alpha t_\alpha = \big(1 + (1 + \alpha)^{-1}(1 + \alpha),\, \alpha\big) = (0, \alpha) = y_\alpha^{-1},
\]
\[
    t_\alpha y_\alpha t_\alpha = \big((1 + \alpha)^{-1}(1 + \alpha^{-1}),\, \alpha^{-1}\big) = (\alpha^{-1}, \alpha^{-1}) = x_\alpha^{-1}.
\]
By Lemma~\ref{lem:rank3-dict}(c), every $\mathcal{P}(G; x_\alpha, y_\alpha)$ is properly self-dual. Finally, just as in Theorem~\ref{thm:odd-duality}, two canonical pairs $(x_\alpha, y_\alpha)$ and $(x_{\alpha'}, y_{\alpha'})$ lie in the same $\Aut(G)$-orbit if and only if $\alpha'$ belongs to the Galois orbit $\mathcal{O}_\alpha := \{\alpha^{2^j} : 0 \le j < e\}$, and $\Gal(\F_{2^e}/\F_2) \cong C_e$ acts freely on $S(H)$ since $\ord(\alpha) = d$ and $\ord_d(2) = e$. Because $\Psi_{(0, \alpha, \id)}$ maps $(x_\alpha^{-1}, y_\alpha^{-1})$ to $(x_{\alpha^{-1}}, y_{\alpha^{-1}})$, enantiomorphic inversion induces $\mathcal{O}_\alpha \mapsto \mathcal{O}_{\alpha^{-1}}$ on the $\varphi(d)/e$ Galois orbits, which has no fixed points by \eqref{eq:even-crit}. Hence there are $\varphi(d)/(2e)$ isomorphism classes.
\end{proof}

Note that \eqref{eq:even-crit} requires $e \ge 3$ and $d \ge 7$ (for $e = 2$ and $d = 3$ we have $-1 \equiv 2 \in \langle 2 \rangle \pmod 3$). Taking $d = 2^e - 1$ shows that the full group $\AGL(1, \F_{2^e})$ is the automorphism group of a chiral polyhedron if and only if $e \ge 3$ (since $2^j + 1 \le 2^{e-1} + 1 < 2^e - 1$ for $0 \le j < e$), yielding $\varphi(2^e - 1)/(2e)$ properly self-dual chiral polyhedra of type $\{2^e - 1, 2^e - 1\}$ (the characteristic-$2$ extension of Heffter's prime-field construction \cite{Biggs1971, DW1980, HW2005, JJ1985}), beginning at $(e, d) = (3, 7)$ with Edmonds' unique chiral map $\{7, 7\}$ of group order $56$.

Combining Proposition~\ref{prop:rank3-only}, Lemma~\ref{lem:subfield-gen}, Theorem~\ref{thm:odd-exist}, and Theorem~\ref{thm:even} completes the picture for arbitrary (not necessarily normal) subgroups of $\AGL(1, \F_q)$.

\begin{corollary}\label{cor:all-subgroups}
Let $q = p^e$ be any prime power. A subgroup $\Gamma \le \AGL(1, \F_q)$ is the automorphism group of a chiral polytope if and only if $\Gamma$ is conjugate in $\AGL(1, \F_q)$ to a normal subgroup $\F_{p^{e'}} \rtimes H$ of $\AGL(1, \F_{p^{e'}})$ over a subfield $\F_{p^{e'}} \subseteq \F_q$ ($e' \mid e$) satisfying \eqref{eq:odd-crit} (when $p$ is odd, $|H| = 2k \ge 4$) or \eqref{eq:even-crit} (when $p = 2$, $|H| = d > 1$). In particular, this classifies all chiral polytopes whose automorphism groups are finite primitive affine permutation groups with abelian point stabilizers.
\end{corollary}

\begin{proof}
The first assertion follows immediately from Proposition~\ref{prop:rank3-only}, Lemma~\ref{lem:subfield-gen}, and Theorems~\ref{thm:odd-exist} and~\ref{thm:even}. For the second, recall that an affine group $V \rtimes H \le \AGL(d, \F_p)$ ($V = \F_p^d$) is primitive on $V$ if and only if $H \le \GL(d, \F_p)$ acts irreducibly on $V$. If $H$ is also abelian, Schur's lemma and Wedderburn's theorem imply that the commutative simple $\F_p$-algebra $\F_p[H] \subseteq \mathrm{End}_{\F_p}(V)$ is a field $\F_{p^d}$, embedding $V \rtimes H$ into $\AGL(1, \F_{p^d})$ as $\F_{p^d} \rtimes H$.
\end{proof}

We conclude with genus formulas and tables of small examples. A finite chiral polyhedron $\mathcal{P}$ of type $\{r, s\}$ with group $G$ has $|G|/s$ vertices, $|G|/2$ edges, and $|G|/r$ faces, so its underlying orientable surface has genus
\[
    g(\mathcal{P}) = 1 + \frac{|G|}{4}\left(1 - \frac{2}{r} - \frac{2}{s}\right).
\]
In Theorem~\ref{thm:odd-exist} ($|G| = 2kp^e$), this gives $g(\mathcal{P}) = 1 + p^e(k - 2)/2$ for $k$ even and $g(\mathcal{P}) = 1 + p^e(k - 3)/2$ for $k$ odd; for $e = 1$, $k = 2$ and $k = 3$ recover the toroidal chiral maps $\{4, 4\}_{(b,c)}$ ($b^2 + c^2 = p$) and $\{3, 6\}_{(b,c)}, \{6, 3\}_{(b,c)}$ ($b^2 + bc + c^2 = p$) of genus $1$ \cite{CM1980}. In Theorem~\ref{thm:even} ($|G| = 2^e d$, $r = s = d$), we obtain $g(\mathcal{P}) = 1 + 2^{e-2}(d - 4)$.

Table~\ref{tab:odd-examples} lists all chiral realizations in Theorem~\ref{thm:odd-exist} for proper odd prime powers $q = p^e \in \{9, 25, 27, 49, 81\}$, where PSD, ISD, and NSD denote proper self-duality, improper self-duality, and non-self-duality, respectively. Notice that for $q = 9$ and $2k = 8$, the unique realization of type $\{8, 8\}$ and genus $10$ is the improperly self-dual map discussed in \cite[pp.~407--408]{DW1980} and \cite[p.~131]{HW2005}; and within the single group $\AGL(1, \F_{25})$, the subgroups $2k = 8, 12, 24$ realize PSD, ISD, and NSD chiral polyhedra respectively, while $2k = 6$ is regular and $2k = 4$ drops to $\AGL(1, \F_5)$. Table~\ref{tab:even-examples} lists all admissible pairs $(e, d)$ in Theorem~\ref{thm:even} for $e \le 7$.

\begin{table}[htbp]
\centering
\caption{Chiral realizations $G = \F_{p^e} \rtimes C_{2k}$ in Theorems~\ref{thm:odd-exist} and~\ref{thm:odd-duality} for $q = p^e \in \{9, 25, 27, 49, 81\}$.}
\label{tab:odd-examples}
\begin{tabular}{cccccccc}
\toprule
$q = p^e$ & $2k$ & $|G| = 2kp^e$ & Type & Duality & Genus $g(\mathcal{P})$ & $N_{\mathrm{iso}}$ & $N_{\mathrm{iso,dual}}$ \\
\midrule
$3^2 = 9$  & $8$  & $72$   & $\{8, 8\}$   & ISD & $10$   & $1$ & $1$ \\
$5^2 = 25$ & $8$  & $200$  & $\{8, 8\}$   & PSD & $26$   & $1$ & $1$ \\
$5^2 = 25$ & $12$ & $300$  & $\{12, 12\}$ & ISD & $51$   & $1$ & $1$ \\
$5^2 = 25$ & $24$ & $600$  & $\{24, 24\}$ & NSD & $126$  & $2$ & $1$ \\
$3^3 = 27$ & $26$ & $702$  & $\{13, 26\}, \{26, 13\}$ & NSD & $136$  & $4$ & $2$ \\
$7^2 = 49$ & $12$ & $588$  & $\{12, 12\}$ & PSD & $99$   & $1$ & $1$ \\
$7^2 = 49$ & $16$ & $784$  & $\{16, 16\}$ & ISD & $148$  & $2$ & $2$ \\
$7^2 = 49$ & $24$ & $1176$ & $\{24, 24\}$ & NSD & $246$  & $2$ & $1$ \\
$7^2 = 49$ & $48$ & $2352$ & $\{48, 48\}$ & NSD & $540$  & $4$ & $2$ \\
$3^4 = 81$ & $16$ & $1296$ & $\{16, 16\}$ & PSD & $244$  & $1$ & $1$ \\
$3^4 = 81$ & $20$ & $1620$ & $\{20, 20\}$ & ISD & $325$  & $1$ & $1$ \\
$3^4 = 81$ & $40$ & $3240$ & $\{40, 40\}$ & NSD & $730$  & $2$ & $1$ \\
$3^4 = 81$ & $80$ & $6480$ & $\{80, 80\}$ & NSD & $1540$ & $4$ & $2$ \\
\bottomrule
\end{tabular}
\end{table}

\begin{table}[htbp]
\centering
\caption{Admissible pairs $(e, d)$ in Theorem~\ref{thm:even} for $1 \le e \le 7$ (all realizations are PSD of type $\{d, d\}$).}
\label{tab:even-examples}
\begin{tabular}{ccccccc}
\toprule
$e$ & $d$ & $|G| = 2^e d$ & Type & $\varphi(d)$ & Genus $g(\mathcal{P})$ & $N(e, d) = \varphi(d)/(2e)$ \\
\midrule
$3$ & $7$   & $56$    & $\{7, 7\}$     & $6$   & $7$    & $1$ \\
$4$ & $15$  & $240$   & $\{15, 15\}$   & $8$   & $45$   & $1$ \\
$5$ & $31$  & $992$   & $\{31, 31\}$   & $30$  & $217$  & $3$ \\
$6$ & $21$  & $1344$  & $\{21, 21\}$   & $12$  & $273$  & $1$ \\
$6$ & $63$  & $4032$  & $\{63, 63\}$   & $36$  & $945$  & $3$ \\
$7$ & $127$ & $16256$ & $\{127, 127\}$ & $126$ & $3937$ & $9$ \\
\bottomrule
\end{tabular}
\end{table}

\section*{Acknowledgments}
The author would like to thank Wei-Juan Zhang for suggesting this problem and for helpful discussions.

\section*{Declarations}

\noindent\textbf{Funding.}
The author declares that no funds, grants, or other support were received during the preparation of this manuscript.

\medskip
\noindent\textbf{Conflict of interest.}
The author has no relevant financial or non-financial interests to disclose, and declares no conflict of interest.

\medskip
\noindent\textbf{Data availability.}
Data sharing is not applicable to this article as no datasets were generated or analyzed during the current study.
\medskip

\noindent\textbf{Use of AI tools.}
During the preparation of this manuscript, the author used generative AI tools for language polishing and assisting with computational verification scripts. The author reviewed, verified, and edited all mathematical arguments, calculations, and references, and takes full responsibility for the content of the manuscript.

\FloatBarrier
\bibliographystyle{plain}
\bibliography{ref}

\end{document}